\documentclass[11pt,a4paper]{article}

\usepackage[a4paper,margin=25mm]{geometry}
\usepackage{lmodern}
\usepackage{microtype}
\usepackage{amsmath,amssymb,amsthm,mathtools}
\usepackage{enumitem}
\usepackage{xcolor}
\usepackage[unicode,colorlinks=true,linkcolor=blue!50!black,citecolor=green!40!black,urlcolor=blue!50!black]{hyperref}

\newtheorem{theorem}{Theorem}[section]
\newtheorem{proposition}[theorem]{Proposition}
\newtheorem{lemma}[theorem]{Lemma}
\newtheorem{corollary}[theorem]{Corollary}
\newtheorem*{theoremA}{Theorem A}
\newtheorem*{theoremB}{Theorem B}

\theoremstyle{definition}

\newtheorem{example}[theorem]{Example}

\theoremstyle{remark}
\newtheorem{remark}[theorem]{Remark}

\newcommand{\N}{\mathbb{N}}
\newcommand{\Z}{\mathbb{Z}}
\newcommand{\R}{\mathbb{R}}
\newcommand{\Aut}{\mathrm{Aut}}
\newcommand{\id}{\mathrm{id}}
\newcommand{\ind}{\mathrm{ind}}

\newcommand{\lex}{\mathrm{lex}}
\newcommand{\Int}{\mathrm{int}}
\newcommand{\Cen}{Z}
\newcommand{\Cent}{C}
\newcommand{\Hgrp}{\mathsf{H}}
\newcommand{\Cspace}{\mathcal{C}}

\title{A topological Dvure\v{c}enskij theorem}
\author{Gao Zhang}
\date{}

\begin{document}
\maketitle

\begin{abstract}
Let $(A,\tau)$ be a topological pseudo MV-algebra whose Dvure\v{c}enskij enveloping $\ell$-group is $G$ with strong unit $u$. If $ku$ lies in the center of $G$ for some integer $k\ge 1$, we prove that $(A,\tau)$ is topologically isomorphic to the unit interval $[0,u]$ of a topological $\ell$-group $(G,\gamma)$, where $\gamma$ is the finest group topology on $G$ making $A\hookrightarrow G$ continuous. Without this assumption, we construct Polish topological pseudo MV-algebras that are not topologically isomorphic to the unit interval of any topological $\ell$-group. For arbitrary $u$, we show that $(A,\tau)$ is topologically isomorphic to the unit interval of $G$ equipped with the inductive limit topology of the bounded stages $[-nu,nu]$ whenever $(A,\tau)$ is locally compact Hausdorff or a $k_\omega$-space, whereas every compact Hausdorff topological pseudo MV-algebra is commutative.
\end{abstract}

\medskip
{\small

}

%======================================================================
\section{Introduction}\label{sec:intro}

By Mundici's representation theorem \cite{Mundici1986}, every MV-algebra is isomorphic to the unit interval $\Gamma(G,u)=[0,u]$ of an abelian lattice-ordered group, or $\ell$-group, $G$ with a strong unit $u$, where $(G,u)$ is unique up to isomorphism. Georgescu and Iorgulescu \cite{GI2001} and Rach\r{u}nek \cite{Rachunek2002} introduced \emph{pseudo MV-algebras}, also called GMV-algebras, as the non-commutative generalization of MV-algebras. Dvure\v{c}enskij \cite{Dvurecenskij2002} extended Mundici's representation to the non-commutative setting: every pseudo MV-algebra $A$ is isomorphic to $\Gamma(G,u)=[0,u]$ for an $\ell$-group $(G,u)$ with strong unit $u$, unique up to isomorphism.

A natural question is whether Dvure\v{c}enskij's representation theorem extends to topological algebras: is every topological pseudo MV-algebra $(A,\tau)$ topologically isomorphic to the unit interval $[0,u]$ of a topological $\ell$-group $(G,\gamma)$ with strong unit $u$? Since the algebraic enveloping $\ell$-group $(G,u)$ is unique up to isomorphism, this asks whether $G$ admits an $\ell$-group topology whose restriction to $A=[0,u]$ coincides with $\tau$.

\subsection{Main results}

Let $(A,\tau)$ be a topological pseudo MV-algebra, not assumed Hausdorff unless stated, identified with $[0,u]\subseteq G$, where $(G,u)$ is its Dvure\v{c}enskij enveloping $\ell$-group and $\Cen(G)$ denotes the center of $G$.

\begin{theoremA}
Suppose $ku\in \Cen(G)$ for some integer $k\ge 1$. Then $(A,\tau)$ is topologically isomorphic to the unit interval $[0,u]$ of a topological $\ell$-group $(G,\gamma)$. More precisely, $G$ admits a finest group topology $\gamma$ making the inclusion $(A,\tau)\hookrightarrow G$ continuous; this $\gamma$ is an $\ell$-group topology with $\gamma|_A=\tau$, and if $\tau$ is Hausdorff, then $\gamma$ is Hausdorff.
\end{theoremA}

\begin{remark}
Let $\sigma(x)=u+x-u$ be conjugation by $u$, and let $a^-=u-a$ and $a^\sim=-a+u$ be the two negations on $A$. The condition $ku\in \Cen(G)$ is equivalent to $\sigma^k=\id$, and for $k=1$ the condition $u\in \Cen(G)$ is equivalent to $a^-=a^\sim$ on $A$. In particular, when $A$ is commutative, $u\in \Cen(G)$ holds automatically, so Theorem~A recovers the commutative results of \cite{MSZ2026,JZY2026}, and hence summability in \cite{JY2026}.
\end{remark}

Without the finite-order assumption on $\sigma$, the topological Dvure\v{c}enskij representation fails. In Section~\ref{sec:counterexamples} we construct Polish topological pseudo MV-algebras $(A,\tau)$ that are not topologically isomorphic to the unit interval of any topological $\ell$-group; in fact, their enveloping $\ell$-group $G$ admits no group topology $\rho$ with $\rho|_A=\tau$, and hence no group homomorphism $j\colon G\to K$ into any topological group $K$ such that $j|_A$ is a topological embedding. In Example~\ref{ex:ce1}, $G\subseteq (\Z\ltimes\R)^{\N}$ has totally ordered fibers; in Example~\ref{ex:ce2}, $G$ is $2$-step nilpotent, representable, and normal-valued. In particular, none of Polishness, $2$-step nilpotency, representability, or normal-valuedness guarantees a topological representation when $\sigma$ has infinite order.

On the other hand, local compactness or the $k_\omega$ property suffices for arbitrary $u$. Here $I_n=[-nu,nu]$ carries its canonical stage topology $\tau_n$ defined in Section~\ref{sec:stage}.

\begin{theoremB}[Theorems~\ref{thm:lc-kw} and~\ref{thm:compact-comm}]
Let $(A,\tau)$ be a Hausdorff topological pseudo MV-algebra whose enveloping $\ell$-group $(G,u)$ has arbitrary strong unit $u$.
\begin{enumerate}[label=\textup{(\arabic*)}]
  \item If $A$ is locally compact or a $k_\omega$-space, then $(A,\tau)$ is topologically isomorphic to the unit interval $[0,u]$ of the Hausdorff topological $\ell$-group $(G,\tau_{\ind})$, where $\tau_{\ind}=\varinjlim \tau_n$ is the inductive limit topology on $G=\bigcup_{n\ge 1}I_n$; moreover, $\tau_{\ind}$ is the finest group topology on $G$ making $(A,\tau)\hookrightarrow G$ continuous.
  \item If $A$ is compact Hausdorff, then $A$ is commutative.
\end{enumerate}
\end{theoremB}

In Theorem~B(1), local compactness cannot be relaxed to Polishness, as shown by Examples~\ref{ex:ce1} and~\ref{ex:ce2}. By Theorem~B(2), any non-commutative example lies outside the compact Hausdorff class.

To prove Theorem~A in the non-commutative setting, we construct $\gamma$ directly from finite sums in $I_1$ and use Holland's representation together with modulo-$3$ increment coordinates to control conjugation by unbounded elements.

\subsection*{Organization}
Section~\ref{sec:stage} introduces the stage topologies $\tau_n$ on $I_n$ and proves their basic algebraic and topological properties. Section~\ref{sec:central} proves Theorem~A and gives examples illustrating the strict inclusions among commutative, central-unit, and finite-order cases. Section~\ref{sec:counterexamples} constructs the Polish counterexamples without centrality. Section~\ref{sec:lc} proves Theorem~B.

%======================================================================
\section{Preliminaries and stage topologies}\label{sec:stage}

\subsection{Conventions and notation}

We write $\ell$-groups $(G,+,0,\vee,\wedge)$ additively without assuming commutativity. Thus $a-b$ means $a+(-b)$ and $-a+b$ means $(-a)+b$. Translations are lattice automorphisms: $c+(a\vee b)+d=(c+a+d)\vee(c+b+d)$, similarly for $\wedge$, and $-(a\vee b)=(-a)\wedge(-b)$. We write $x^+=x\vee 0$, $(-x)^+=(-x)\vee 0$, and $|x|=x\vee(-x)$. For a subset $E\subseteq G$, $\Cent_G(E)=\{g\in G : g+e=e+g\text{ for all } e\in E\}$ is its centralizer, and $\Cen(G)=\Cent_G(G)$ is the center of $G$.

An element $u\in G$ is a \emph{strong unit} if $u\ge 0$ and for every $g\in G$ there exists $n\in\N$ with $g\le nu$, and hence $-nu\le g\le nu$ for some $n\in\N$. We set
\[
  I_n = [-nu,nu] = \{x\in G : -nu\le x\le nu\},\qquad A = [0,u],\qquad \sigma(x)=u+x-u.
\]
Then $G=\bigcup_{n\ge 0}I_n$, and $\sigma$ is an $\ell$-group automorphism of $G$ preserving $u$, $A$, and each $I_n$. The pseudo MV-algebra operations on $A$ are
\[
  a\oplus b=(a+b)\wedge u,\qquad a^-=u-a,\qquad a^\sim=-a+u.
\]
By Dvure\v{c}enskij's theorem \cite[Theorem~3.9, Theorem~5.4, and Section~6]{Dvurecenskij2002}, every pseudo MV-algebra is isomorphic to $\Gamma(G,u)=[0,u]$ for a unital $\ell$-group $(G,u)$, unique up to isomorphism. Throughout, we identify $A$ with $[0,u]\subseteq G$.

A \emph{topological pseudo MV-algebra} is a pair $(A,\tau)$ for which $\oplus\colon A\times A\to A$ and $^-,^\sim\colon A\to A$ are continuous. A \emph{group topology} on $G$ makes $+\colon G\times G\to G$ and $-\colon G\to G$ continuous; an \emph{$\ell$-group topology} additionally makes $\vee,\wedge\colon G\times G\to G$ continuous. A group topology $\rho$ on $G$ \emph{extends} $\tau$ if $\rho|_A=\tau$.

\subsection{Stage topologies \texorpdfstring{$\tau_n$}{tau\_n}}

In this subsection we extend the topology $\tau$ from $A=[0,u]$ to each bounded stage $I_n=[-nu,nu]$ and show that all $\ell$-group operations are continuous on bounded stages. For $m\ge 0$ and $k\in\Z$, define
\[
  r_m(x)=(x\wedge mu)\vee(-mu),\qquad \pi_k(x)=\big((x-ku)\wedge u\big)\vee 0.
\]
The following two lemmas hold for any strong unit $u$, not necessarily central.

\begin{lemma}\label{lem:stage-decomp}
For all $y\in G$, $a\in A$, and $k\in\Z$,
\[
  \pi_k(a+y)=\big(a+\pi_{k-1}(y)-u\big)^+\oplus\pi_k(y).
\]
\end{lemma}

\begin{proof}
Replacing $y$ by $y-ku$ reduces to $k=0$. Since $\pi_{-1}(y)-u=(y\wedge 0)\vee(-u)$ and $a-u\le 0$, we have
\[
  E:=(a+\pi_{-1}(y)-u)^+=\big((a+(y\wedge 0))\vee(a-u)\big)^+=\big(a+(y\wedge 0)\big)^+.
\]
As $y\wedge 0\le 0$, we get $0\le E\le a\le u$, so $E\in A$. Using $(y\wedge 0)+y^+=y$ and $a\ge 0$, right-adding $y^+$ gives
\[
  E+y^+=(a+y)\vee y^+=(a+y)^+.
\]
Finally, since $E\ge 0$ implies $E+u\ge u$, distributivity yields
\[
  E\oplus\pi_0(y)=\big(E+(y^+\wedge u)\big)\wedge u=(E+y^+)\wedge(E+u)\wedge u=(a+y)^+\wedge u=\pi_0(a+y).\qedhere
\]
\end{proof}

\begin{lemma}\label{lem:recon}
If $x\in I_n$, then
\begin{equation}\label{eq:recon}
  x = \pi_{n-1}(x)+\pi_{n-2}(x)+\cdots+\pi_{-n}(x)-nu,
\end{equation}
with indices in decreasing order, and $\pi_k(x)=0$ for $k\ge n$ while $\pi_k(x)=u$ for $k<-n$.
\end{lemma}

\begin{proof}
For $k\ge n$ we have $x-ku\le 0$, so $\pi_k(x)=0$; for $k\le -n-1$ we have $x-ku\ge u$, so $\pi_k(x)=u$. For any $y\ge 0$, $y-(y\wedge u)=0\vee(y-u)=(y-u)^+$, so $y=(y-u)^++\pi_0(y)$. Setting $y^{(k)}=(y-ku)^+$, distributivity gives $\pi_0(y^{(k)})=\pi_k(y)$ and $(y^{(k)}-u)^+=y^{(k+1)}$. Iterating yields $y=y^{(N)}+\pi_{N-1}(y)+\cdots+\pi_0(y)$. Putting $y=x+nu\in [0,2nu]$ and $N=2n$ gives $y^{(2n)}=0$, and $\pi_k(x+nu)=\pi_{k-n}(x)$ yields~\eqref{eq:recon}.
\end{proof}

\begin{lemma}\label{lem:A-terms}
Let $(A,\tau)$ be a topological pseudo MV-algebra. The maps $(b-a)^+$, $(-a+b)^+$, $a\vee b$, $a\wedge b$, $(a+b-u)^+$ from $A^2\to A$ and $\sigma^{\pm 1}\colon A\to A$ are continuous.
\end{lemma}

\begin{proof}
They are expressed by continuous pseudo MV-terms: $(b-a)^+=(a\oplus b^\sim)^-$, $(-a+b)^+=(b^-\oplus a)^\sim$, $a\vee b=(b-a)^+\oplus a$, $a\wedge b=(a-(-b+a)^+)^+$, $(a+b-u)^+=(a-b^-)^+$, $\sigma(a)=a^{--}$, and $\sigma^{-1}(a)=a^{\sim\sim}$.
\end{proof}

Define $\iota_n\colon I_n\to A^{2n}$ by $\iota_n(x)=(\pi_{n-1}(x),\dots,\pi_{-n}(x))$ and $\varrho_n\colon A^{2n}\to I_n$ by $\varrho_n(a_1,\dots,a_{2n})=a_1+\cdots+a_{2n}-nu$. By~\eqref{eq:recon}, $\varrho_n\circ\iota_n=\id_{I_n}$, so $\iota_n$ is injective. We endow $I_n$ with the \emph{stage topology} $\tau_n$, defined as the initial topology induced by $\iota_n$, or equivalently by $\pi_k\colon I_n\to A$ for $-n\le k<n$.

\begin{lemma}\label{lem:sum-pi}
For every $N\ge 0$ and $k\in\Z$, the map $(a_1,\dots,a_N)\mapsto \pi_k(a_1+\cdots+a_N)$, $A^N\to A$, is continuous.
\end{lemma}

\begin{proof}
We argue by induction on $N$. The base case $N=0$ is constant. For $N\ge 1$, write $y=a_2+\cdots+a_N$. By Lemma~\ref{lem:stage-decomp}, $\pi_k(a_1+y)=(a_1+\pi_{k-1}(y)-u)^+\oplus\pi_k(y)$, which is continuous by the induction hypothesis and Lemma~\ref{lem:A-terms}.
\end{proof}

\begin{proposition}\label{prop:stage-top}
Let $(A,\tau)$ be a topological pseudo MV-algebra.
\begin{enumerate}[label=\textup{(\arabic*)}]
  \item $\varrho_n\colon A^{2n}\to (I_n,\tau_n)$ is continuous; thus $\iota_n$ identifies $I_n$ with a retract of $A^{2n}$, which is closed if $\tau$ is Hausdorff.
  \item $\tau_1|_A=\tau$, and $\tau_m|_{I_n}=\tau_n$ whenever $n\le m$.
  \item With respect to the stage topologies, the maps $+\colon I_n\times I_m\to I_{n+m}$, $-\colon I_n\to I_n$, $\vee,\wedge\colon I_n\times I_n\to I_n$, $r_m\colon I_n\to I_m$, and $(g,x)\mapsto g+x-g\colon I_n\times I_m\to I_{2n+m}$ are continuous.
\end{enumerate}
\end{proposition}

\begin{proof}
\textup{(1)} Since $\pi_k(\varrho_n(a))=\pi_{k+n}(a_1+\cdots+a_{2n})$, Lemma~\ref{lem:sum-pi} implies that $\varrho_n$ is continuous. Hence $\iota_n\circ\varrho_n$ is a continuous retraction of $A^{2n}$ onto $\iota_n(I_n)$. When $\tau$ is Hausdorff, $\iota_n(I_n)=\{a\in A^{2n} : \iota_n\varrho_n(a)=a\}$ is closed.

\textup{(2)} For $a\in A$, $\pi_0(a)=a$ and $\pi_{-1}(a)=u$, so $\tau_1|_A=\tau$. For $x\in I_n\subseteq I_m$, Lemma~\ref{lem:recon} shows that all coordinates $\pi_k(x)$ with $k\notin [-n,n-1]$ are constant, equal to $0$ or $u$, so $\tau_m|_{I_n}=\tau_n$.

\textup{(3)} For addition, write $x=\sum_{i=1}^{2n}a_i-nu\in I_n$ and $y=\sum_{j=1}^{2m}b_j-mu\in I_m$ using their $\pi$-coordinates. Since $-nu+b=\sigma^{-n}(b)-nu$, we have
\[
  x+y=\varrho_{n+m}\big(a_1,\dots,a_{2n},\sigma^{-n}(b_1),\dots,\sigma^{-n}(b_{2m})\big),
\]
which is continuous by~\textup{(1)} and Lemma~\ref{lem:A-terms}.

For negation, we claim that $\pi_k(-x)=\sigma^{k+1}(\pi_{-k-1}(x)^\sim)$ for all $x\in G$ and $k\in\Z$. Indeed, using $-(a\wedge b)=(-a)\vee(-b)$, $-(a\vee b)=(-a)\wedge(-b)$, and distributivity, we have
\[
  \pi_{-k-1}(x)^\sim=\big((-(k+1)u-x)\vee(-u)\big)\wedge 0+u=\big((-(k+1)u-x+u)\vee 0\big)\wedge u.
\]
Applying $\sigma^{k+1}(z)=(k+1)u+z-(k+1)u$ maps $-(k+1)u-x+u$ to $-x-ku$ while fixing $0$ and $u$, yielding $\pi_k(-x)$. By Lemma~\ref{lem:A-terms}, $-\colon I_n\to I_n$ is continuous.

For the lattice operations, since right translation and $z\mapsto (z\wedge u)\vee 0$ are lattice homomorphisms, each $\pi_k$ is a lattice homomorphism, so $\vee,\wedge\colon I_n\times I_n\to I_n$ are continuous by Lemma~\ref{lem:A-terms}. For $r_m\colon I_n\to I_m$, set $M=\max(n,m)$. Then $r_m$ is given on $I_M$ by lattice operations with the constants $\pm mu\in I_M$, and its image lies in $I_m$, so continuity follows from~\textup{(2)}. Finally, conjugation is a composition of addition and negation.
\end{proof}

\begin{corollary}\label{cor:l-terms}
Let $t(x_1,\dots,x_r)$ be any $\ell$-group term built from variables $x_1,\dots,x_r$ and constants $0,u$ using $+,-,\vee,\wedge$. For any $n_1,\dots,n_r\ge 0$, there exists $M\ge 0$ such that $t(I_{n_1}\times\cdots\times I_{n_r})\subseteq I_M$ and $t\colon I_{n_1}\times\cdots\times I_{n_r}\to I_M$ is continuous with respect to the stage topologies. Moreover, if the image of $t$ on $I_{n_1}\times\cdots\times I_{n_r}$ is contained in $I_{M'}$ for some $M'\ge 0$, then $t\colon I_{n_1}\times\cdots\times I_{n_r}\to I_{M'}$ is also continuous. Fixed parameters from $G$ are also allowed, by treating them as additional variables and restricting to a point.
\end{corollary}

\begin{proof}
We induct on the complexity of $t$. If $t$ is a variable $x_i$ or a constant $0,u$, take $M=n_i$ or $M=1$; projections and constant maps are continuous. For the inductive step, if $t_1,t_2$ map $I_{n_1}\times\cdots\times I_{n_r}$ continuously into $I_{M_1},I_{M_2}$, then by Proposition~\ref{prop:stage-top}(2)--(3), $t_1+t_2$ maps continuously into $I_{M_1+M_2}$, $-t_1$ maps continuously into $I_{M_1}$, and $t_1\vee t_2$ and $t_1\wedge t_2$ map continuously into $I_{\max(M_1,M_2)}$. The statement for $I_{M'}$ follows from Proposition~\ref{prop:stage-top}(2) applied to $I_{M'}\subseteq I_{\max(M,M')}$, and fixed parameters follow by freezing variables in a continuous map.
\end{proof}

\begin{lemma}\label{lem:rho-stage}
If $\rho$ is any group topology on $G$ making $(A,\tau)\hookrightarrow (G,\rho)$ continuous, then $(I_n,\tau_n)\hookrightarrow (G,\rho)$ is continuous for every $n\ge 0$. If in addition $\rho$ is an $\ell$-group topology with $\rho|_A=\tau$, then $\rho|_{I_n}=\tau_n$.
\end{lemma}

\begin{proof}
By~\eqref{eq:recon}, $x\in I_n$ is a finite sum of the $\tau_n$-continuous $A$-valued maps $\pi_k(x)$ and the constant $-nu$. When $\rho$ is an $\ell$-group topology with $\rho|_A=\tau$, each coordinate map $\pi_k\colon (I_n,\rho|_{I_n})\to(A,\tau)$ is continuous, giving $\tau_n\subseteq\rho|_{I_n}$.
\end{proof}

%======================================================================
\section{Central strong units and finite-order \texorpdfstring{$u$}{u}-conjugation}\label{sec:central}

Throughout Sections~\ref{sec:central-gamma}--\ref{sec:central-lattice}, we assume $u\in \Cen(G)$. Then the following properties hold:
\begin{itemize}
  \item[\textup{(C0)}] $g+ju=ju+g$ for all $g\in G$ and $j\in\Z$; hence $g+I_1-g=I_1$ and $g+A-g=A$.
  \item[\textup{(C1)}] For any $x,y\in G$ with $x+y=y+x$, the $\ell$-subgroup generated by $\{x,y\}$ is abelian. Indeed, $B:=\Cent_G(\Cent_G(\{x,y\}))$ is an abelian $\ell$-subgroup containing $x,y$, because centralizers of subsets are $\ell$-subgroups. Consequently, $n(x\vee y)=nx\vee ny$ and $n(x\wedge y)=nx\wedge ny$ for all $n\ge 0$ and all elements of this $\ell$-subgroup.
  \item[\textup{(C2)}] For each fixed $g\in G$, conjugation $x\mapsto g+x-g$ is a continuous map $(I_1,\tau_1)\to(I_1,\tau_1)$ by~\textup{(C0)} and Proposition~\ref{prop:stage-top}(2)--(3).
\end{itemize}

The proof proceeds as follows: we first define the candidate finest group topology $\gamma$ from finite sums in $I_1$ (Section~\ref{sec:central-gamma}), then use Holland's representation and modulo-$3$ increment coordinates $\theta$ (Section~\ref{sec:coord}) to build an auxiliary group topology $\rho_\theta$ controlling conjugation by unbounded elements (Section~\ref{sec:kappa}); this yields word reordering, single-letter stability, continuity of truncations, and exactness $\gamma|_{I_n}=\tau_n$ (Section~\ref{sec:exact}), and finally continuity of the lattice operations (Section~\ref{sec:central-lattice}).

\subsection{The group topology \texorpdfstring{$\gamma$}{gamma}}\label{sec:central-gamma}

A \emph{symmetric zero-neighborhood sequence} is a sequence $W=(W_q)_{q\ge 1}$ of $\tau_1$-neighborhoods of $0$ in $I_1$ with $W_q=-W_q$. For $q\ge 1$, define
\begin{align*}
  S_q(W)=\big\{w_{q_1}+\cdots+w_{q_k} :\ & k\ge 0,\ w_{q_i}\in W_{q_i},\\
  & q_1,\dots,q_k\ge q\text{ pairwise distinct, in arbitrary order}\big\},
\end{align*}
and set $S(W)=S_1(W)$, with the empty sum equal to $0$.

\begin{proposition}\label{prop:gamma-group}
The family $\{S(W)\}$ is a neighborhood base at $0$ for a unique group topology $\gamma$ on $G$.
\end{proposition}

\begin{proof}
We check the filter-base axioms for a group topology neighborhood base at $0$, which require neither openness of the base sets nor Hausdorffness \cite[Chapter~III, \S 1.2]{BourbakiGT}:
\begin{enumerate}[label=\textup{(\arabic*)}]
  \item $0\in S(W)$, and $S(W\cap W')\subseteq S(W)\cap S(W')$ where $(W\cap W')_q=W_q\cap W'_q$.
  \item $-S(W)=S(W)$, since $-(w_{q_1}+\cdots+w_{q_k})=(-w_{q_k})+\cdots+(-w_{q_1})$ and each $W_q$ is symmetric.
  \item Setting $W'_q=W_{2q-1}\cap W_{2q}$ gives $S(W')+S(W')\subseteq S(W)$ by assigning odd indices to the first summand and even indices to the second.
  \item Given $g\in G$, by~\textup{(C2)} pick symmetric $\tau_1$-neighborhoods $W'_q$ of $0$ with $g+W'_q-g\subseteq W_q$; then $g+S(W')-g\subseteq S(W)$.\qedhere
\end{enumerate}
\end{proof}

\begin{lemma}\label{lem:absorb}
Let $\rho$ be any group topology on $G$ making $(A,\tau)\hookrightarrow (G,\rho)$ continuous, and let $(O_q)_{q\ge 0}$ be a sequence of $\rho$-neighborhoods of $0$ satisfying $O_q+O_q+O_q\subseteq O_{q-1}$ for all $q\ge 1$. If $W=(W_q)_{q\ge 1}$ is a symmetric zero-neighborhood sequence with $W_q\subseteq O_q\cap I_1$, then $S_q(W)\subseteq O_{q-1}$ for all $q\ge 1$. In particular, $\rho\subseteq\gamma$.
\end{lemma}

\begin{proof}
For fixed $N\ge 0$, let $S_{q,N}(W)$ be the set of words in $S_q(W)$ using only indices $\le N$. We show $S_{q,N}(W)\subseteq O_{q-1}$ by downward induction on $q\in\{1,\dots,N+1\}$. The base case $S_{N+1,N}(W)=\{0\}$ is trivial. For $q+1\Rightarrow q$, any $x\in S_{q,N}(W)$ has the form $x=a+w_q+b$ with $w_q\in W_q\cup\{0\}\subseteq O_q$ and $a,b\in S_{q+1,N}(W)\subseteq O_q$, so $x\in O_q+O_q+O_q\subseteq O_{q-1}$. Since $S_q(W)=\bigcup_{N\ge q-1}S_{q,N}(W)$, the first claim follows. For $\rho\subseteq\gamma$, given any $\rho$-neighborhood $O_0$ of $0$, choose $(O_q)_{q\ge 1}$ inductively and pick symmetric $\tau_1$-neighborhoods $W_q\subseteq O_q\cap I_1$ via Lemma~\ref{lem:rho-stage}; then $S(W)\subseteq O_0$.
\end{proof}

\subsection{Holland representation and modulo-\texorpdfstring{$3$}{3} increment coordinates}\label{sec:coord}

For a totally ordered set $\Omega$, $\Aut(\Omega)$ denotes the $\ell$-group of order-preserving bijections of $\Omega$ with composition $(f+g)(t)=f(g(t))$, pointwise order, inverse $(-f)(t)=f^{-1}(t)$, and pointwise $\max/\min$. Thus $(ju)(t)=u^j(t)$ for $j\in\Z$. By Holland's theorem \cite{Holland1963,Darnel1995}, $G$ admits an $\ell$-embedding $G\hookrightarrow\prod_{i\in\mathcal{I}}\Aut(\Omega_i)$ acting transitively on each $\Omega_i$. If $u(t)=t$ for some $t\in\Omega$, then for every $g\in G$ choosing $n$ with $-nu\le g\le nu$ gives $g(t)=t$, so $\Omega=\{t\}$ and deleting $\Omega$ preserves injectivity. Thus we may assume every component $\Omega$ satisfies $u(t)>t$ for all $t\in\Omega$. Then for any $s,t\in\Omega$, transitivity gives $g(t)=s$ and hence $u^{-n}(t)\le s\le u^n(t)$ for some $n\in\N$.

\begin{lemma}\label{lem:crossing}
On a component $\Omega$ with $u>\id$, if $f\in G$ commutes with $u$ and satisfies $f(t_1)\ge t_1$ and $f(t_0)<t_0$ for some $t_0,t_1\in\Omega$, then $n|f|<u$ on $\Omega$ for every $n\ge 0$.
\end{lemma}

\begin{proof}
Since $f(t_1)\ge t_1$ while $f(t_0)<t_0$ and $f$ commutes with $u$, shifting $t_0$ by a power of $u$ yields $t_1<t_0<u(t_1)$. Put $v=|f|\ge 0$, which also commutes with $u$. By induction on $r\ge 0$, $t_1\le f^r(t_1)\le f^{r+1}(t_1)\le f^r(t_0)\le t_0$. At $q=f^r(t_1)$, $f(q)\ge q$ implies $f^{-1}(q)\le q$ and hence $v(q)=f(q)$, so $v^r(t_1)=f^r(t_1)\le t_0$. Given $s\in\Omega$, shift by a power of $u$ so that $s\in[t_1,u(t_1))$. For any $n\ge 0$, if $s<v^n(t_1)$, then $v^n(s)\le v^{2n}(t_1)\le t_0<u(t_1)\le u(s)$; if $s\ge v^n(t_1)$, then $v^n(s)<v^n(u(t_1))=u(v^n(t_1))\le u(s)$.
\end{proof}

For $g\in G$ and $k\in\Z$, set $\Delta_k(g):=\pi_{k-1}(g)-\pi_k(g)\in A$. For $r\in\Z/3\Z$, define
\[
  d_r(g):=\sum_{k\equiv r\pmod 3}\Delta_k(g),\qquad \theta(g):=\big(d_0(g),d_1(g),d_2(g)\big).
\]
For $d=(d_0,d_1,d_2)\in A^3$ and $r\in\Z/3\Z$, set $\chi_r(d):=d_{r+1}-d_{r-1}\in I_1$ and $\lambda_r(d):=(4d_r-u)^+$. Note that on any bounded stage $I_n$, each $d_r$ is given by a fixed $\ell$-group term in $g$ and $u$, so it commutes with the $\ell$-homomorphism $G\to\Aut(\Omega)$ on every Holland component $\Omega$; in particular, Lemma~\ref{lem:coord}(1) below also applies on the image of $G$ in $\Aut(\Omega)$.

\begin{lemma}\label{lem:coord}
The following hold for every $g\in G$:
\begin{enumerate}[label=\textup{(\arabic*)}]
  \item For every $n\ge 0$ and $g\in I_n$, the sum defining $d_r(g)$ has only terms with $|k|\le n$ nonzero, satisfies $d_r(g)\in A$, $\theta(-g)=(d_0(g),d_2(g),d_1(g))$, and $d_i(g+mu)=d_{i-m}(g)$ for all $m\in\Z$. Moreover, $\theta\colon (I_n,\tau_n)\to A^3$ is continuous.
  \item On every component $\Omega$ with $u>\id$, if $\lambda_r(\theta(g))(t)>t$ for some $t\in\Omega$, then there exists $j\equiv r\pmod 3$ such that $g=ju+\chi_r(\theta(g))$ on $\Omega$.
  \item On every component $\Omega$ with $u>\id$, $\bigvee_{r\in\Z/3\Z}\lambda_r(\theta(g))\ge u$.
\end{enumerate}
\end{lemma}

\begin{proof}
\textup{(1)} By Lemma~\ref{lem:recon}, $\pi_k(g)=0$ for $k\ge n$ and $\pi_k(g)=u$ for $k<-n$, so $\Delta_k(g)=0$ for $|k|>n$. Since $u\in \Cen(G)$, by~\textup{(C1)} all $\Delta_k(g)$ lie in the abelian $\ell$-subgroup generated by $\{g,u\}$, are $\ge 0$, and telescope to $\sum_{k=-n}^n\Delta_k(g)=\pi_{-n-1}(g)-\pi_n(g)=u$; hence $0\le d_r(g)\le u$. Moreover, since $u\in \Cen(G)$, the identity $\pi_k(-g)=u-\pi_{-k-1}(g)$ gives $\Delta_k(-g)=\Delta_{-k}(g)$, so $d_r(-g)=d_{-r}(g)$. Since $\pi_k(g+mu)=\pi_{k-m}(g)$, we get $d_i(g+mu)=d_{i-m}(g)$. Continuity follows from Corollary~\ref{cor:l-terms}.

\textup{(2)--(3)} Fix $g\in G$ and a component $\Omega$ with $u>\id$. Pick $t_0\in\Omega$ and let $j\in\Z$ be such that $u^j(t_0)\le g(t_0)<u^{j+1}(t_0)$. Put $f=g-ju$ and $f'=g-(j+1)u=f-u$. We distinguish two cases on $\Omega$.

\emph{Case 1:} $0\le f\le u$ on $\Omega$. Then $\pi_k(g)=0$ for $k\ge j+1$, $\pi_j(g)=f$, and $\pi_k(g)=u$ for $k\le j-1$. Hence the only possibly nonzero increments are $\Delta_j(g)=u-f$ and $\Delta_{j+1}(g)=f$, so $d_j=u-f$, $d_{j+1}=f$, and $d_{j-1}=0$, with indices taken modulo~$3$. Thus $\lambda_{j-1}=0$, $\chi_j=d_{j+1}=f=g-ju$, and $\chi_{j+1}=-d_j=f-u=g-(j+1)u$. By~\textup{(C1)}, $2(d_j\vee d_{j+1})\ge d_j+d_{j+1}=u$, so $\lambda_j\vee\lambda_{j+1}=(4(d_j\vee d_{j+1})-u)^+\ge u$.

\emph{Case 2:} $f$ does not satisfy $0\le f\le u$ on $\Omega$. Note that $f(t_0)\ge t_0$ and $f'(t_0)<t_0$. If $f(t_1)<t_1$ for some $t_1$, Lemma~\ref{lem:crossing} gives $n|f|<u$ for all $n\ge 0$, so $d_j=u-|f|$, $d_{j+1}=f^+$, and $d_{j-1}=(-f)^+$. If instead $f'(t_1)\ge t_1$ for some $t_1$, Lemma~\ref{lem:crossing} gives $n|f'|<u$ for all $n\ge 0$, so $d_{j+1}=u-|f'|$, $d_{j+2}=f'^+$, and $d_j=(-f')^+$. In either case, letting $m\in\{j,j+1\}$ and $h=g-mu$, we have $n|h|<u$ for all $n\ge 0$, and the increments are $d_m=u-|h|$, $d_{m+1}=h^+$, and $d_{m-1}=(-h)^+$. Therefore $\lambda_{m\pm 1}\le (4|h|-u)^+=0$, $\chi_m=h^+-(-h)^+=h=g-mu$, and $\lambda_m=3u-4|h|>2u>u$.

Both~\textup{(2)} and~\textup{(3)} follow from Cases~1 and~2.
\end{proof}

\subsection{The conjugation-control topology \texorpdfstring{$\rho_\theta$}{rho\_theta}}\label{sec:kappa}

\begin{proposition}\label{prop:kappa}
When $u\in \Cen(G)$, there exists a group topology $\rho_\theta$ on $G$ such that:
\begin{enumerate}[label=\textup{(\arabic*)}]
  \item $\rho_\theta|_{I_1}=\tau_1$, and in particular $\rho_\theta|_A=\tau$;
  \item conjugation $(G,\rho_\theta)\times (I_1,\tau_1)\to (I_1,\tau_1)$, $(g,w)\mapsto g+w-g$, is continuous.
\end{enumerate}
\end{proposition}

\begin{proof}
Define continuous maps $M=(M_0,M_1,M_2)\colon A^3\times A^3\to A^3$ and $P\colon A^3\times I_1\to I_1$ by
\[
  M_i(d,d')=\bigvee_{r,s\in\Z/3\Z}\Big(d_{i-r-s}\big(\chi_r(d)+\chi_s(d')\big)\wedge\lambda_r(d)\wedge\lambda_s(d')\Big),
\]
and, for $w\in A$,
\[
  P_0(d,w)=\bigvee_{r\in\Z/3\Z}\Big(\big(\chi_r(d)+w-\chi_r(d)\big)\wedge \lambda_r(d)\Big),
\]
setting $P(d,w):=P_0(d,w^+)-P_0(d,(-w)^+)$ for all $w\in I_1$. By~\textup{(C0)}, $0\le\chi_r(d)+a-\chi_r(d)\le u$ for every $a\in A$, so $P_0(d,a)\in A$ and hence $P(d,w)\in[-u,u]=I_1$ for every $(d,w)\in A^3\times I_1$. Continuity of $M$ and $P$ follows from Lemma~\ref{lem:coord}(1), Corollary~\ref{cor:l-terms}, and~\textup{(C0)}.

We verify on each component $\Omega$ with $u>\id$ that for all $a,b,g\in G$ and $w\in A$:
\[
  M_i(\theta(a),\theta(b))=d_i(a+b),\qquad P_0(\theta(g),w)=g+w-g.
\]
For $M_i$, set $c=d_i(a+b)\in[0,u]$. For any $(r,s)\in(\Z/3\Z)^2$ and $t\in\Omega$, if $\lambda_r(\theta(a))(t)=t$ or $\lambda_s(\theta(b))(t)=t$, then the $(r,s)$-term fixes $t$ and hence is $\le c(t)$. Otherwise, Lemma~\ref{lem:coord}(2) gives $a=ju+\chi_r(\theta(a))$ with $j\equiv r$ and $b=j'u+\chi_s(\theta(b))$ with $j'\equiv s$, so Lemma~\ref{lem:coord}(1) on $\Omega$ yields $d_{i-r-s}(\chi_r(\theta(a))+\chi_s(\theta(b)))=c$ on $\Omega$, and the $(r,s)$-term is $\le c(t)$. By Lemma~\ref{lem:coord}(3), at each $t\in\Omega$ some pair $(r,s)$ satisfies $\lambda_r(\theta(a))(t),\lambda_s(\theta(b))(t)\ge u(t)$, achieving $c(t)$. Thus $M_i(\theta(a),\theta(b))=c$.

Similarly, for $P_0$ and $w\in A$, put $c=g+w-g\in A$. Each $r$-term in the join is $\le c(t)$ at every $t\in\Omega$: it fixes $t$ when $\lambda_r(\theta(g))(t)=t$, and equals $c(t)\wedge\lambda_r(\theta(g))(t)$ otherwise by Lemma~\ref{lem:coord}(2) and $ju\in \Cen(G)$. By Lemma~\ref{lem:coord}(3), some $r$ satisfies $\lambda_r(\theta(g))(t)\ge u(t)\ge c(t)$, achieving $c(t)$. Thus $P_0(\theta(g),w)=c$. Since $w=w^+-(-w)^+$ and conjugation is a homomorphism, $P(\theta(g),w)=P_0(\theta(g),w^+)-P_0(\theta(g),(-w)^+)=g+w-g$ for all $w\in I_1$.

Consequently, the image $K:=\theta(G)\subseteq A^3$ equipped with the subspace topology is a topological group with multiplication $M$, identity $\theta(0)$, and, by Lemma~\ref{lem:coord}(1), inversion $(d_0,d_1,d_2)\mapsto (d_0,d_2,d_1)$, and $\theta\colon G\to K$ is a group homomorphism. Let $\rho_\theta$ be the initial topology on $G$ induced by $\theta$ (note that $\rho_\theta$ need not be Hausdorff, since $3u\in\ker\theta$). Then $\rho_\theta$ is a group topology on $G$, and conjugation $(g,w)\mapsto P(\theta(g),w)$ is continuous $(G,\rho_\theta)\times(I_1,\tau_1)\to(I_1,\tau_1)$.

Finally, $\theta|_{I_1}\colon (I_1,\tau_1)\to A^3$ is continuous by Lemma~\ref{lem:coord}(1), giving $\rho_\theta|_{I_1}\subseteq\tau_1$. Conversely, for every $w\in I_1$ we have $\Delta_1(w)=w^+$, $\Delta_0(w)=u-|w|$, $\Delta_{-1}(w)=(-w)^+$, and all other $\Delta_k(w)=0$, so $\theta(w)=(u-|w|,w^+,(-w)^+)$ and $\chi_0(\theta(w))=d_1(w)-d_2(w)=w$. Since $\chi_0\colon A^3\to(I_1,\tau_1)$ is continuous, $\tau_1\subseteq\rho_\theta|_{I_1}$.
\end{proof}

\subsection{Word reordering, single-letter stability, and exactness}\label{sec:exact}

Let $S_q^\downarrow(W)$ be the set of elements of $S_q(W)$ expressible as $w_{q_1}+\cdots+w_{q_k}$ with strictly decreasing indices $q_1>q_2>\cdots>q_k\ge q$ and $w_{q_i}\in W_{q_i}$.

\begin{lemma}\label{lem:reorder}
For every symmetric zero-neighborhood sequence $W$, there exists a symmetric zero-neighborhood sequence $W'$ such that $S(W')\subseteq S_1^\downarrow(W)$.
\end{lemma}

\begin{proof}
Let $\rho_\theta$ be the group topology from Proposition~\ref{prop:kappa}. For each $q\ge 1$, continuity of conjugation $(G,\rho_\theta)\times I_1\to I_1$ at $(0,0)$ yields a $\rho_\theta$-neighborhood $V_q$ of $0$ and a symmetric $\tau_1$-neighborhood $W''_q\subseteq I_1$ of $0$ such that $g+w-g\in W_q$ for all $g\in V_q$ and $w\in W''_q$. Choose $\rho_\theta$-neighborhoods $O_q$ of $0$ inductively with $O_0=G$, $O_q\subseteq V_q$, and $O_q+O_q+O_q\subseteq O_{q-1}$, and pick symmetric $\tau_1$-neighborhoods $W'_q\subseteq O_q\cap W''_q$ of $0$. By Lemma~\ref{lem:absorb} applied to $\rho=\rho_\theta$, we have $S_{q+1}(W')\subseteq O_q\subseteq V_q$ for all $q\ge 1$.

For fixed $N\ge 0$, we show by downward induction on $q\in\{1,\dots,N+1\}$ that every $x\in S_{q,N}(W')$ belongs to $S_q^\downarrow(W)$ using only indices $\le N$. For $q=N+1$ this is trivial. For $q+1\Rightarrow q$, if index $q$ does not occur in $x$ there is nothing to show. Otherwise write $x=a+w_q+b$ with $a,b,a+b\in S_{q+1,N}(W')$ and rewrite
\[
  x=(a+b)+(-b+w_q+b).
\]
Since $-b\in S_{q+1}(W')\subseteq V_q$ (by symmetry of $W'$) and $w_q\in W''_q$, we have $-b+w_q+b\in W_q$. Applying the induction hypothesis to $a+b\in S_{q+1,N}(W')$ and appending $-b+w_q+b$ on the right gives a strictly decreasing word in $S_q^\downarrow(W)$.
\end{proof}

\begin{proposition}\label{prop:stability}
Let $\mathcal{F}$ be a filter on $G$ all of whose members contain $0$. Suppose that for every $F\in\mathcal{F}$ there exist $F'\in\mathcal{F}$ and a $\tau_1$-neighborhood $W$ of $0$ in $I_1$ such that $F'+W\subseteq F$. Then every $F\in\mathcal{F}$ is a $\gamma$-neighborhood of $0$.
\end{proposition}

\begin{proof}
Fix $F_0\in\mathcal{F}$. Replacing each neighborhood by its intersection with its negative, inductively choose $F_q\in\mathcal{F}$ and symmetric $\tau_1$-neighborhoods $W_q\subseteq I_1$ of $0$ for $q\ge 1$ such that $F_q+W_q\subseteq F_{q-1}$. For any fixed $N\ge 0$, let $S_{q,N}^\downarrow(W)$ be the set of words in $S_q^\downarrow(W)$ using only indices $\le N$. We show $S_{q,N}^\downarrow(W)\subseteq F_{q-1}$ by downward induction on $q\in\{1,\dots,N+1\}$. The base case $S_{N+1,N}^\downarrow(W)=\{0\}\subseteq F_N$ holds because $0\in F_N$. For $q+1\Rightarrow q$, every $x\in S_{q,N}^\downarrow(W)$ has the form $x=z+w_q$ with $z\in S_{q+1,N}^\downarrow(W)\subseteq F_q$ and $w_q\in W_q$, where $w_q=0$ if index $q$ does not occur, giving $x\in F_q+W_q\subseteq F_{q-1}$. Hence $S_1^\downarrow(W)=\bigcup_{N\ge 0}S_{1,N}^\downarrow(W)\subseteq F_0$. By Lemma~\ref{lem:reorder}, there exists $W'$ with $S(W')\subseteq S_1^\downarrow(W)\subseteq F_0$, so $F_0$ is a $\gamma$-neighborhood of $0$.
\end{proof}

\begin{lemma}\label{lem:trunc}
For all $m,C\ge 0$, $z\in G$, and $w\in I_C$,
\[
  r_m(z+w)=r_m\big(r_{m+C}(z)+w\big),\qquad r_m(w+z)=r_m\big(w+r_{m+C}(z)\big).
\]
\end{lemma}

\begin{proof}
Since $-Cu\le w\le Cu$, we have $\alpha:=(m+C)u+w\ge mu$ and $\beta:=-(m+C)u+w\le -mu$. Because right translation is a lattice automorphism, $r_{m+C}(z)+w=((z+w)\wedge\alpha)\vee\beta$. Applying $r_m$, since $\beta\le -mu\le mu$ and $\alpha\ge mu$, distributivity yields $(((z+w)\wedge\alpha)\vee\beta)\wedge mu=((z+w)\wedge mu)\vee\beta$, and joining with $-mu$ absorbs $\beta$, giving $r_m(r_{m+C}(z)+w)=r_m(z+w)$. The second identity follows symmetrically from $w+(m+C)u\ge mu$ and $w-(m+C)u\le -mu$.
\end{proof}

\begin{corollary}\label{cor:trunc-cont}
For every $L\ge 0$, the truncation $r_L\colon (G,\gamma)\to(I_L,\tau_L)$ is continuous.
\end{corollary}

\begin{proof}
Let $\mathcal{F}$ be the filter on $G$ generated by the sets $r_L^{-1}(H)$, where $L\ge 0$ and $H$ is a $\tau_L$-neighborhood of $0$ in $I_L$. If $L_1\le L_2$, then $r_{L_1}=r_{L_1}\circ r_{L_2}$ and $r_{L_1}\colon I_{L_2}\to I_{L_1}$ is continuous by Proposition~\ref{prop:stage-top}(3), so $r_{L_1}^{-1}(H_1)\cap r_{L_2}^{-1}(H_2)=r_{L_2}^{-1}(r_{L_1}|_{I_{L_2}}^{-1}(H_1)\cap H_2)$. Thus these sets form a filter base for $\mathcal{F}$, and each contains $0$. Given $r_L^{-1}(H)$, by Corollary~\ref{cor:l-terms} the map $(h,w)\mapsto r_L(h+w)\colon I_{L+1}\times I_1\to I_L$ is continuous at $(0,0)$, yielding a $\tau_{L+1}$-neighborhood $H'$ of $0$ in $I_{L+1}$ and a $\tau_1$-neighborhood $W$ of $0$ in $I_1$ with $r_L(H'+W)\subseteq H$. For any $s\in r_{L+1}^{-1}(H')$ and $w\in W$, Lemma~\ref{lem:trunc} gives $r_L(s+w)=r_L(r_{L+1}(s)+w)\in H$, so $r_{L+1}^{-1}(H')+W\subseteq r_L^{-1}(H)$. By Proposition~\ref{prop:stability}, every $r_L^{-1}(H)$ is a $\gamma$-neighborhood of $0$.

For continuity of $r_L$ at an arbitrary $x\in I_C$, let $U$ be a $\tau_L$-neighborhood of $r_L(x)$ in $I_L$. By Corollary~\ref{cor:l-terms}, pick a $\tau_{L+C}$-neighborhood $H$ of $0$ in $I_{L+C}$ with $r_L(x+H)\subseteq U$. Then $r_{L+C}^{-1}(H)$ is a $\gamma$-neighborhood of $0$, and for every $s\in r_{L+C}^{-1}(H)$, Lemma~\ref{lem:trunc} yields $r_L(x+s)=r_L(x+r_{L+C}(s))\in U$.
\end{proof}

\begin{theorem}\label{thm:exact}
For every $n\ge 0$, $\gamma|_{I_n}=\tau_n$, and in particular $\gamma|_A=\tau$. Moreover, if $\tau$ is Hausdorff, then $\gamma$ is Hausdorff.
\end{theorem}

\begin{proof}
Since $r_n\colon (G,\gamma)\to (I_n,\tau_n)$ is continuous by Corollary~\ref{cor:trunc-cont} and $r_n|_{I_n}=\id_{I_n}$, the identity map $(I_n,\gamma|_{I_n})\to(I_n,\tau_n)$ is continuous, so $\tau_n\subseteq\gamma|_{I_n}$. For the reverse inclusion, given $x\in A$ and a symmetric zero-neighborhood sequence $W$, the map $y\mapsto -x+y$ from $A$ to $I_1$ is continuous and vanishes at $x$, so its preimage of $W_1\subseteq S(W)$ is a $\tau$-neighborhood of $x$. Hence $(A,\tau)\hookrightarrow(G,\gamma)$ is continuous, and Lemma~\ref{lem:rho-stage} yields $\gamma|_{I_n}\subseteq\tau_n$. Finally, if $\tau$ is Hausdorff, then each $(I_n,\tau_n)\hookrightarrow A^{2n}$ is Hausdorff. For any $0\ne x\in G$, choose $n\ge 1$ with $x\in I_n$ and a $\tau_n$-neighborhood $U$ of $0$ in $I_n$ with $x\notin U$. By Corollary~\ref{cor:trunc-cont}, $r_n^{-1}(U)$ is a $\gamma$-neighborhood of $0$ in $G$ with $x\notin r_n^{-1}(U)$; therefore $\gamma$ is Hausdorff.
\end{proof}

\subsection{Continuity of the lattice operations}\label{sec:central-lattice}

Define $D(x,s):=-x^++(x+s)^+$ for $x,s\in G$. Then $D(x,0)=0$ and $D(x,s+w)=D(x,s)+D(x+s,w)$ for all $x,s,w\in G$.

\begin{lemma}\label{lem:left-inc}
For all $x\in G$ and $w\in I_1$, $D(x,w)=D(r_1(x),w)$ and
\begin{equation}\label{eq:D-bound}
  -u\le w\wedge 0\le D(x,w)\le w^+\le u.
\end{equation}
\end{lemma}

\begin{proof}
Using $-x^++x=x\wedge 0$ and left translation, we obtain
\[
  D(x,w)=\big((x\wedge 0)+w\big)\vee(-x^+).
\]
Since $x=(x+w)+(-w)\le (x+w)^++(-w)^+$ and $0\le (x+w)^++(-w)^+$, we have $x^+\le (x+w)^++(-w)^+$. Left-adding $-x^+$ and right-adding $-(-w)^+=w\wedge 0$ gives $D(x,w)\ge w\wedge 0$. Similarly, $x+w\le x^++w^+$ and $0\le x^++w^+$ imply $(x+w)^+\le x^++w^+$, hence $D(x,w)\le w^+$, establishing~\eqref{eq:D-bound}. Next, using $-(a\wedge b)=(-a)\vee(-b)$ and $r_1(x)\vee 0=(x\vee 0)\wedge u$, we have $r_1(x)\wedge 0=(x\wedge 0)\vee(-u)$ and $-r_1(x)^+=(-x^+)\vee(-u)$, so
\[
  D(r_1(x),w)=D(x,w)\vee(-u+w)\vee(-u).
\]
Since $w\in I_1$, we have $-u+w\le w\wedge 0\le D(x,w)$ and $-u\le w\wedge 0\le D(x,w)$, so the extra terms are absorbed and $D(r_1(x),w)=D(x,w)$.
\end{proof}

\begin{theorem}\label{thm:lattice-cont}
The map $x\mapsto x^+$ is $\gamma$-continuous. Consequently, $\vee,\wedge\colon G\times G\to G$ are $\gamma$-continuous and $\gamma$ is an $\ell$-group topology.
\end{theorem}

\begin{proof}
Fix $x\in I_C$. We must show that for every $\gamma$-neighborhood $N$ of $0$, the set $\{s\in G : D(x,s)\in N\}$ is a $\gamma$-neighborhood of $0$. Consider the filter $\mathcal{F}_x$ on $G$ generated by the sets
\[
  F(M,N):=M\cap\{s\in G : D(x,s)\in N\},
\]
as $M,N$ range over $\gamma$-neighborhoods of $0$. Since $F(M_1,N_1)\cap F(M_2,N_2)=F(M_1\cap M_2,N_1\cap N_2)$ and $D(x,0)=0$, these sets form a filter base for $\mathcal{F}_x$ whose members all contain $0$.

Given $F(M,N)$, since $\gamma$ is a group topology we may choose $\gamma$-neighborhoods $M_1,N_1$ of $0$ with $M_1+M_1\subseteq M$ and $N_1+N_1\subseteq N$. By Theorem~\ref{thm:exact}, $(I_1,\tau_1)\hookrightarrow(G,\gamma)$ is continuous, so $M_1\cap I_1$ and $N_1\cap I_1$ are $\tau_1$-neighborhoods of $0$ in $I_1$. By Lemma~\ref{lem:left-inc}, \eqref{eq:D-bound}, and Corollary~\ref{cor:l-terms}, the map $\Phi\colon I_{C+1}\times I_1\to I_1$, $\Phi(h,w):=D(r_1(x+h),w)$, is continuous and vanishes at $(0,0)$. Hence there exist a $\tau_{C+1}$-neighborhood $H$ of $0$ in $I_{C+1}$ and a $\tau_1$-neighborhood $W_0$ of $0$ in $I_1$ with $\Phi(H\times W_0)\subseteq N_1\cap I_1$. By Corollary~\ref{cor:trunc-cont}, $r_{C+1}^{-1}(H)$ is a $\gamma$-neighborhood of $0$, so $M':=M_1\cap r_{C+1}^{-1}(H)$ is a $\gamma$-neighborhood of $0$ and $W:=W_0\cap M_1\cap I_1$ is a $\tau_1$-neighborhood of $0$ in $I_1$.

For any $s\in F(M',N_1)$ and $w\in W$, we have $s,w\in M_1$, hence $s+w\in M_1+M_1\subseteq M$. Moreover, $r_{C+1}(s)\in H$ and $w\in W_0$, so Lemmas~\ref{lem:left-inc} and~\ref{lem:trunc} give
\[
  D(x+s,w)=D(r_1(x+s),w)=D\big(r_1(x+r_{C+1}(s)),w\big)=\Phi(r_{C+1}(s),w)\in N_1.
\]
By the identity $D(x,s+w)=D(x,s)+D(x+s,w)$, it follows that $D(x,s+w)\in N_1+N_1\subseteq N$, so $s+w\in F(M,N)$. Thus $F(M',N_1)+W\subseteq F(M,N)$, and Proposition~\ref{prop:stability} implies that $F(M,N)$, and therefore $\{s\in G : D(x,s)\in N\}$, is a $\gamma$-neighborhood of $0$.

Finally, $x\vee y=(x-y)^++y$ and $x\wedge y=-((-x)\vee(-y))$ are continuous because $\gamma$ is a group topology.
\end{proof}

\subsection{Proof of Theorem~A and examples}

\begin{proof}[Proof of Theorem~A]
When $u\in \Cen(G)$, the result follows from Proposition~\ref{prop:gamma-group}, Lemma~\ref{lem:absorb}, Theorem~\ref{thm:exact}, and Theorem~\ref{thm:lattice-cont}.

Now suppose $ku\in \Cen(G)$ for some $k\ge 1$. Set $u'=ku$, $A'=[0,ku]\subseteq I_k$, and $\tau'=\tau_k|_{A'}$. By Corollary~\ref{cor:l-terms}, which does not require $u\in \Cen(G)$, $(A',\tau')$ is a topological pseudo MV-algebra with central strong unit $u'$ and the same enveloping $\ell$-group $G$. Applying the central case to $(A',\tau')$ yields an $\ell$-group topology $\gamma'$ on $G$ with $\gamma'|_{A'}=\tau'$, hence $\gamma'|_A=\tau_k|_A=\tau$. If $\rho$ is any group topology making $(A,\tau)\hookrightarrow(G,\rho)$ continuous, Lemma~\ref{lem:rho-stage} makes $(A',\tau')\hookrightarrow(G,\rho)$ continuous, so $\rho\subseteq\gamma'$. Finally, if $\tau$ is Hausdorff then so is $\tau'$, hence $\gamma'$ is Hausdorff.
\end{proof}

\begin{example}\label{ex:central-nontrivial}
Let $F=\Z\ltimes\R$ be the totally ordered group with $(n,x)+(m,y)=(n+m,\,x+2^ny)$ and the lexicographic order, endowed with the product topology of discrete $\Z$ and Euclidean $\R$. Equip $\Z\times_{\lex} F$ with the product topology of discrete $\Z$ and $F$, and let $A_0=\Gamma(\Z\times_{\lex} F,(1,(0,0)))$ with the subspace topology. Since the discrete $\Z$-coordinates partition $\Z\times_{\lex} F$ into clopen pieces on which the lattice operations are continuous, $\Z\times_{\lex} F$ is a topological $\ell$-group, and $A_0$ is a Polish, non-commutative topological pseudo MV-algebra with central strong unit.
\begin{enumerate}[label=\textup{(\arabic*)}]
  \item The countable product $A_0^{\N}$ is a Polish, non-commutative topological pseudo MV-algebra with central strong unit. Since $A_0$ is non-compact, $A_0^{\N}$ is not locally compact; as every first-countable Hausdorff $k_\omega$-space is locally compact \cite{FT1977}, $A_0^{\N}$ is not $k_\omega$ either, and hence lies outside Theorem~B(1).
  \item Let $A_{\mathrm{nlc}}$ be a Hausdorff commutative topological MV-algebra that is not locally convex, for instance \cite[Example~3.7]{MSZ2026}. Then $A=A_{\mathrm{nlc}}\times A_0^{\N}$ is Hausdorff and non-commutative with central strong unit. Since both local compactness and the $k_\omega$ property are inherited by closed subspaces, and $\{0\}\times A_0^{\N}$ is a closed copy of $A_0^{\N}$, $A$ is neither locally compact nor $k_\omega$. Moreover, $A$ admits no locally solid $\ell$-group topology extension: such an extension would restrict to a locally solid one on the first factor, whereas by \cite[Proposition~6.7]{MSZ2026} a commutative topological MV-algebra admitting a locally solid $\ell$-group topology extension must be locally convex.
  \item To show that finite-order $u$-conjugation strictly generalizes central strong units, endow $\R^2$ with the componentwise order and the order-$2$ automorphism $\phi(x,y)=(y,x)$, and form the lexicographic semidirect product $G_2=\Z\ltimes_\phi\R^2$ with $(m,v_1)+(n,v_2)=(m+n,v_1+\phi^m(v_2))$ and strong unit $u=(1,(0,0))$. Endowed with the product topology of discrete $\Z$ and Euclidean $\R^2$, $G_2$ is a topological $\ell$-group, and $A_2=\Gamma(G_2,u)$ satisfies $u\notin\Cen(G_2)$---for $a=(0,(1,0))\in A_2$ we have $u+a-u=(0,(0,1))\neq a$ and thus $a^-\neq a^\sim$---while $\sigma^2=\id$, that is, $2u\in\Cen(G_2)$. The countable product $A_2^{\N}$ is a Polish topological pseudo MV-algebra that is neither locally compact nor $k_\omega$ (by the same argument as in~\textup{(1)}), with non-central strong unit and $\sigma^2=\id$, so Theorem~A applies.
\end{enumerate}
In~\textup{(1)} and~\textup{(3)}, the enveloping $\ell$-group of $A_0^{\N}$ (respectively $A_2^{\N}$) is the bounded product inside $(\Z\times_{\lex} F)^{\N}$ (respectively $G_2^{\N}$), on which the subspace topology from the product topology gives an $\ell$-group topology extension, while Theorem~A yields the finest one.
\end{example}

%======================================================================
\section{Counterexamples without centrality}\label{sec:counterexamples}

In this section we construct two Polish topological pseudo MV-algebras $(A,\tau)$ that are not topologically isomorphic to the unit interval of any topological $\ell$-group; in fact, their enveloping $\ell$-group $G$ admits no group topology $\rho$ with $\rho|_A=\tau$. We begin with two short lemmas used in both examples.

\begin{lemma}\label{lem:ce-cont}
Let $X=\bigsqcup_{k\ge 1}X_k$ be a disjoint union of finite nonempty sets with normalized counting measures $\mu_k$, and let $E\in\{\R,\Z\}$. Put $\|f\|_k=\int_{X_k}|f|\,d\mu_k=\frac{1}{|X_k|}\sum_{s\in X_k}|f(s)|$, $\|f\|=\sup_k\|f\|_k$, and $\Cspace(X,E)=\{f\colon X\to E : \|f\|_k\to 0\}$. Endow $\{0,1\}^X$ with the product topology and $\Cspace(X,E)$ with the metric topology induced by $\|\cdot\|$. If $\Psi\colon \{0,1\}^2\times E^r\to E$ is continuous in its $E^r$-variable and satisfies $|\Psi(i,j;\xi)|\le K\sum_{l=1}^r|\xi_l|$ for some constant $K>0$, then $(n,n',\xi)\mapsto \Psi(n(\cdot),n'(\cdot);\xi(\cdot))$ is a continuous map $\{0,1\}^X\times\{0,1\}^X\times\Cspace(X,E)^r\to\Cspace(X,E)$.
\end{lemma}

\begin{proof}
Fix $(n_0,n_0',\xi_0)$ and $\varepsilon>0$. Write $\|\xi\|_k=\sum_{l=1}^r\|\xi_l\|_k$ and pick $k_0$ such that $\|\xi_0\|_k\le\varepsilon$ for all $k\ge k_0$. Let $J=\bigsqcup_{k<k_0}X_k$. Since $J$ is finite, we can choose $\delta\in(0,\varepsilon)$ so small that whenever $n=n_0$, $n'=n_0'$ on $J$, and $\|\xi_l-\xi_{0,l}\|<\delta$ for $l=1,\dots,r$, the values of $\Psi$ differ by at most $\varepsilon$ on every $X_k$ with $k<k_0$. For $k\ge k_0$, we have $\|\xi\|_k\le\|\xi_0\|_k+r\varepsilon\le(r+1)\varepsilon$, so the difference has $\|\cdot\|_k$-norm at most $K(r+2)\varepsilon$. Thus the output lies in $\Cspace(X,E)$ and varies continuously.
\end{proof}

\begin{lemma}\label{lem:ce-obstruction}
Let $(A,\tau)$ be a topological pseudo MV-algebra with enveloping $\ell$-group $G$. Suppose there exist a sequence $p_k\to 0$ in $(A,\tau)$, a $\tau$-neighborhood $V$ of $0$ in $A$, and elements $y_{N,k}\in A$ for $1\le N\le k$ such that:
\begin{enumerate}[label=\textup{(\roman*)}]
  \item for every $\tau$-neighborhood $U_A$ of $0$ in $A$, there exists $N\ge 1$ with $y_{N,k}\in U_A$ for all sufficiently large $k$;
  \item $Np_k+y_{N,k}-Np_k\in A\setminus V$ for all $1\le N\le k$.
\end{enumerate}
Then $G$ admits no group topology $\rho$ with $\rho|_A=\tau$.
\end{lemma}

\begin{proof}
Suppose for contradiction that such a group topology $\rho$ exists. Choose $\rho$-neighborhoods $V_0,U$ of $0$ with $V_0\cap A\subseteq V$ and $U+U-U\subseteq V_0$. By~\textup{(i)}, pick $N\ge 1$ so that $y_{N,k}\in U\cap A$ for all sufficiently large $k$. Since $p_k\to 0$ in $\rho$, we have $Np_k\to 0$ in $\rho$, so we can pick a large $k\ge N$ with $Np_k\in U$. Then $Np_k+y_{N,k}-Np_k\in (U+U-U)\cap A\subseteq V$, contradicting~\textup{(ii)}.
\end{proof}

\begin{example}\label{ex:ce1}
Let $F=\Z\times\R$ with group operation $(n,x)+(m,y)=(n+m,\,x+2^ny)$, identity $(0,0)$, and inverse $-(n,x)=(-n,-2^{-n}x)$. The set $F_+=\{(n,x) : n>0\}\cup\{(0,x) : x\ge 0\}$ is closed under addition, satisfies $F_+\cap(-F_+)=\{(0,0)\}$ and $F_+\cup(-F_+)=F$, and is conjugation-invariant since $(n,x)+(m,y)-(n,x)=(m,\,x+2^ny-2^mx)$ lies in $F_+$ whenever $(m,y)\in F_+$. Hence $F$ is a totally ordered group with the lexicographic order on $\Z\times\R$.

Inside the $\ell$-group $F^{\N}$ with coordinatewise operations and order, define
\[
  G=\{(n,x)\in F^{\N} : n\colon \N\to\Z\text{ is bounded and }x\in c_0(\N)\},\qquad u=(\mathbf{1},0).
\]
Since $2^{\pm n}$ is bounded whenever $n$ is bounded, $G$ is closed under $+$ and $-$. Since $F$ is totally ordered, $(n,x)\vee(m,y)$ and $(n,x)\wedge(m,y)$ select one of the two inputs at each coordinate, so $G$ is an $\ell$-subgroup of $F^{\N}$ with strong unit $u$. Notice that $\sigma^k(0,x)=(0,2^kx)$, so $\sigma$ has infinite order. The unit interval
\[
  A=[0,u]=\big\{(n,x)\in G : n(s)\in\{0,1\},\ n(s)=0\Rightarrow x(s)\ge 0,\ n(s)=1\Rightarrow x(s)\le 0\big\}
\]
is a closed subset of the Polish space $\{0,1\}^{\N}\times(c_0(\N),\|\cdot\|_\infty)$, hence Polish with the subspace topology $\tau$.

On the discrete coordinate $n$, the operations $^-,^\sim,\oplus,\vee,\wedge$ act pointwise as $1-n$, $\max(n,m)$, or $\min(n,m)$. On the $c_0$-coordinate, $x^-$ and $x^\sim$ act as $-2^{1-n}x$ and $-2^{-n}x$, $\oplus$ acts via $(x+y,\, \min(x+y,0),\, \min(x+2y,0),\, 0)$ for $(n,m)=(0,0),(0,1),(1,0),(1,1)$, and $\vee,\wedge$ select $\max(x,y),\min(x,y),x$, or $y$. All satisfy Lemma~\ref{lem:ce-cont} with $X_k=\{k\}$, $E=\R$, and $K=2$, so $(A,\tau)$ is a Polish topological pseudo MV-algebra.

Now set $p_k=(\mathbf{1}_{\{k\}},0)\in A$, $y_{N,k}=(0,2^{-N}e_k)\in A$, and $V=\{(n,x)\in A : \|x\|_\infty<1\}$. Then $p_k\to 0$ in $(A,\tau)$, $\|2^{-N}e_k\|_\infty=2^{-N}\to 0$ as $N\to\infty$, and $Np_k+y_{N,k}-Np_k=(0,e_k)\in A\setminus V$. By Lemma~\ref{lem:ce-obstruction}, the enveloping $\ell$-group $G$ admits no group topology $\rho$ with $\rho|_A=\tau$.
\end{example}

\begin{example}\label{ex:ce2}
Let $\Hgrp=\Z^3$ with group law $(n,x,z)+(n',x',z')=(n+n',\,x+x',\,z+z'+nx')$, inverse $-(n,x,z)=(-n,-x,-z+nx)$, and conjugation $(n,x,z)+(m,y,w)-(n,x,z)=(m,\,y,\,w+ny-mx)$. Then $\Hgrp$ is $2$-step nilpotent, with center $\{0\}\times\{0\}\times\Z$ and abelian quotient $\Z^2$, and the lexicographic order on $\Z^3$ is a bi-invariant total order on $\Hgrp$.

Let $X=\bigsqcup_{k\ge 1}X_k$ be a disjoint union of finite sets with $|X_k|=k$, and let $\Cspace=\Cspace(X,\Z)$ as in Lemma~\ref{lem:ce-cont}. Define
\[
  G=\{(n,x,z)\in \Hgrp^X : n\colon X\to\Z\text{ is bounded and }x,z\in\Cspace\},\qquad u=(\mathbf{1},0,0).
\]
Then $G$ is an $\ell$-subgroup of $\Hgrp^X$ with strong unit $u$. Since $\Hgrp$ is totally ordered and $2$-step nilpotent, $G$ is $2$-step nilpotent, representable, and hence normal-valued, as every representable $\ell$-group is normal-valued \cite{Darnel1995}. Note that $\sigma^k(0,x,0)=(0,x,kx)$, so $\sigma$ has infinite order. Since $\Cspace=\Cspace(X,\Z)$ is closed in the Banach space $\Cspace(X,\R)$ (a $c_0$-sum of finite-dimensional spaces), it is complete, and finitely supported functions are countable and dense, so $\Cspace$ is Polish. Because norm convergence implies pointwise convergence and $\Z$ is discrete, the coordinatewise lexicographic inequalities defining $A=[0,u]$ are closed; hence $A$ is a closed subset of the Polish space $\{0,1\}^X\times\Cspace^2$ and therefore Polish with the subspace topology $\tau$.

Every coordinate of $u-(n,x,z)=(1-n,-x,-z+(n-1)x)$, $-(n,x,z)+u=(1-n,-x,-z+nx)$, $(n,x,z)\oplus(n',x',z')$, $\vee$, and $\wedge$ satisfies Lemma~\ref{lem:ce-cont} with $E=\Z$ and $K=1$, so $(A,\tau)$ is a Polish topological pseudo MV-algebra.

Now set $p_k=(\mathbf{1}_{X_k},0,0)\in A$ and $V=\{(n,x,z)\in A : \|z\|<1\}$. For $1\le N\le k$, choose $E_{N,k}\subseteq X_k$ with $|E_{N,k}|=\lceil k/N\rceil$ and put $y_{N,k}=(0,\mathbf{1}_{E_{N,k}},0)\in A$. Then $\frac{1}{N}\le\mu_k(E_{N,k})\le\frac{2}{N}$, so $p_k\to 0$ and $\|\mathbf{1}_{E_{N,k}}\|\le 2/N$, which gives condition~\textup{(i)} of Lemma~\ref{lem:ce-obstruction}. Moreover,
\[
  Np_k+y_{N,k}-Np_k=(0,\mathbf{1}_{E_{N,k}},N\mathbf{1}_{E_{N,k}})\in A\setminus V
\]
since $\|N\mathbf{1}_{E_{N,k}}\|=N\mu_k(E_{N,k})\ge 1$. By Lemma~\ref{lem:ce-obstruction}, the enveloping $\ell$-group $G$ admits no group topology $\rho$ with $\rho|_A=\tau$.
\end{example}

%======================================================================
\section{Locally compact, \texorpdfstring{$k_\omega$}{k\_omega}, and compact Hausdorff spaces}\label{sec:lc}

In this section, $u\in G$ is again arbitrary and not assumed central.

\subsection{Inductive limits and finite products}

For a union $X=\bigcup_{n\ge 1}X_n$ of spaces with $X_n\subseteq X_{n+1}$ topological embeddings, let $\tau_{\ind}^X$ denote the inductive limit topology on $X$: $O\subseteq X$ is open if and only if $O\cap X_n$ is open in $X_n$ for all $n$.

\begin{lemma}[cf.\ {\cite{HSTH2001}}]\label{lem:ind-prod}
If all $X_n$ and $Y_n$ are locally compact Hausdorff, then $\tau_{\ind}^X\times\tau_{\ind}^Y=\tau_{\ind}^{X\times Y}$ on $X\times Y=\bigcup_{n\ge 1}(X_n\times Y_n)$.
\end{lemma}

\begin{proof}
For completeness we include a direct proof. Clearly $\tau_{\ind}^X\times\tau_{\ind}^Y\subseteq\tau_{\ind}^{X\times Y}$. Conversely, let $O$ be $\tau_{\ind}^{X\times Y}$-open and $(x,y)\in O$ with $(x,y)\in X_{n_0}\times Y_{n_0}$. Inductively construct compact sets $K_n\subseteq X_n$ and $L_n\subseteq Y_n$ for $n\ge n_0$ with $K_{n_0}=\{x\}$, $L_{n_0}=\{y\}$, $K_n\times L_n\subseteq O$, $K_n\subseteq \Int_{X_{n+1}}(K_{n+1})$, and $L_n\subseteq \Int_{Y_{n+1}}(L_{n+1})$: given $K_n,L_n$, Wallace's tube lemma produces open sets $U'\supseteq K_n$ in $X_{n+1}$ and $V'\supseteq L_n$ in $Y_{n+1}$ with $U'\times V'\subseteq O$, and local compactness yields compact $K_{n+1}\subseteq U'$ and $L_{n+1}\subseteq V'$ containing $K_n$ and $L_n$ in their interiors. Setting $U=\bigcup_{n\ge n_0}K_n$ and $V=\bigcup_{n\ge n_0}L_n$, we have $(x,y)\in U\times V\subseteq O$, and $U\cap X_m=\bigcup_{n\ge m,\,n>n_0}(\Int_{X_n}K_n)\cap X_m$ is open in $X_m$ for every $m$; similarly $V\cap Y_m$ is open in $Y_m$ for every $m$.
\end{proof}

Let $\tau_{\ind}$ denote the inductive limit topology on $G=\bigcup_{n\ge 1}(I_n,\tau_n)$.

\begin{lemma}\label{lem:ind-exact}
For any topological pseudo MV-algebra $(A,\tau)$, $\tau_{\ind}|_{I_n}=\tau_n$ for all $n\ge 1$. Moreover, if $\tau$ is Hausdorff, then $\tau_{\ind}$ is Hausdorff.
\end{lemma}

\begin{proof}
Always $\tau_{\ind}|_{I_n}\subseteq\tau_n$. Conversely, by Proposition~\ref{prop:stage-top}(3), $r_n|_{I_m}\colon I_m\to I_n$ is continuous for every $m$, so $r_n\colon (G,\tau_{\ind})\to (I_n,\tau_n)$ is continuous. If $V\subseteq I_n$ is $\tau_n$-open, then $r_n^{-1}(V)$ is $\tau_{\ind}$-open and $r_n^{-1}(V)\cap I_n=V$. If $\tau$ is Hausdorff, then each $(I_n,\tau_n)\hookrightarrow A^{2n}$ is Hausdorff; for distinct $x,y\in G$, choosing $n\ge 1$ with $x,y\in I_n$ and pulling back disjoint $\tau_n$-neighborhoods along $r_n$ separates $x$ and $y$ in $(G,\tau_{\ind})$.
\end{proof}

\begin{theorem}\label{thm:lc-kw}
Let $(A,\tau)$ be a Hausdorff topological pseudo MV-algebra whose enveloping $\ell$-group $(G,u)$ has arbitrary strong unit $u$. Assume that either:
\begin{enumerate}[label=\textup{(\alph*)}]
  \item $A$ is locally compact; or
  \item $A$ is a $k_\omega$-space, meaning that $A=\bigcup_{j\ge 1}K_j$ for an ascending chain of compact subsets $K_j$ such that $O\subseteq A$ is open if and only if $O\cap K_j$ is open in $K_j$ for all $j$.
\end{enumerate}
Then $\tau_{\ind}$ is a Hausdorff $\ell$-group topology on $G$ with $\tau_{\ind}|_{I_n}=\tau_n$, so $(A,\tau)$ is topologically isomorphic to the unit interval $[0,u]$ of $(G,\tau_{\ind})$. Moreover, $\tau_{\ind}$ is the finest group topology on $G$ making $(A,\tau)\hookrightarrow G$ continuous.
\end{theorem}

\begin{proof}
We first verify that $(G,\tau_{\ind})\times(G,\tau_{\ind})$ carries the inductive limit topology $\tau_{\ind}^{G\times G}$ of $(I_n\times I_n)_{n\ge 1}$. Always $\tau_{\ind}\times\tau_{\ind}\subseteq\tau_{\ind}^{G\times G}$.

In case~\textup{(a)}, Proposition~\ref{prop:stage-top}(1) identifies $I_n$ with a closed subspace of $A^{2n}$, so each $I_n$ is locally compact Hausdorff and Lemma~\ref{lem:ind-prod} applies directly.

In case~\textup{(b)}, iterating Lemma~\ref{lem:ind-prod} implies that each $A^{2n}$ carries the inductive limit topology of $(K_j^{2n})_{j\ge 1}$; see \cite{FT1977}. Set $C_j=\bigcup_{n\le j}\varrho_n(K_j^{2n})\subseteq I_j$ with the subspace topology from $\tau_j$. Since $\tau_{j+1}|_{I_j}=\tau_j$ by Proposition~\ref{prop:stage-top}(2), $(C_j)_{j\ge 1}$ is an ascending chain of compact subsets covering $G$, with each $C_j\hookrightarrow C_{j+1}$ a topological embedding. Moreover, $\tau_{\ind}$ coincides with the inductive limit topology of $(C_j)_{j\ge 1}$: if $O\cap C_j$ is open in $C_j$ for all $j$, then for every $n$ and all $j\ge n$, $\varrho_n^{-1}(O)\cap K_j^{2n}$ is open in $K_j^{2n}$ by continuity of $\varrho_n\colon K_j^{2n}\to C_j$ (and hence also for $j<n$, since $K_j\subseteq K_n$), so $\varrho_n^{-1}(O)$ is open in $A^{2n}$ and hence $O\cap I_n=\iota_n^{-1}(\varrho_n^{-1}(O))$ is open in $I_n$. Applying Lemma~\ref{lem:ind-prod} to $(C_j)$ shows that $\tau_{\ind}\times\tau_{\ind}$ equals the inductive limit topology of $(C_j\times C_j)$, which is at least as fine as $\tau_{\ind}^{G\times G}$ since each $C_j\times C_j\hookrightarrow I_j\times I_j$ is continuous. Hence $\tau_{\ind}\times\tau_{\ind}=\tau_{\ind}^{G\times G}$.

Now by Proposition~\ref{prop:stage-top}(3), $+,\vee,\wedge$ map each $I_n\times I_n$ continuously into $I_{2n}\hookrightarrow (G,\tau_{\ind})$, hence are continuous on $G\times G$; negation is continuous on each $I_n$, hence on $G$. Exactness and Hausdorffness follow from Lemma~\ref{lem:ind-exact}, and maximality follows from Lemma~\ref{lem:rho-stage}.
\end{proof}

\begin{example}\label{ex:lc-noncentral}
The algebra $\Gamma(\Z\ltimes\R,(1,0))$ with the usual topology is locally compact, $k_\omega$, and non-commutative with non-central strong unit and infinite-order $\sigma$, so Theorem~\ref{thm:lc-kw} applies. Meanwhile, Examples~\ref{ex:ce1} and~\ref{ex:ce2} show that for arbitrary $u$, local compactness in Theorem~\ref{thm:lc-kw} cannot be relaxed to Polishness.
\end{example}

\subsection{Compact Hausdorff topological pseudo MV-algebras}

\begin{theorem}\label{thm:compact-comm}
Every compact Hausdorff topological pseudo MV-algebra $(A,\tau)$ is commutative, that is, an MV-algebra.
\end{theorem}

\begin{proof}
We first show that bounded stages are order-complete. Each $I_m=\varrho_m(A^{2m})$ is compact Hausdorff with continuous lattice operations, so its order relation $\{(x,y) : x\wedge y=x\}$ is closed \cite[Chapter~VI]{GHKLMS2003}. Let $(x_i)$ be an upward-directed net in $I_m$ and let $b\in I_m$ be a cluster point. For each $i$, the net is eventually in the closed set $\{y\in I_m : y\ge x_i\}$, so $b\ge x_i$; for any upper bound $c\in I_m$, the net lies in $\{y\in I_m : y\le c\}$, so $b\le c$. Thus $b=\sup_{I_m}x_i$. If $c\in G$ is any upper bound in $G$, then $c\wedge mu\in I_m$ (as $c\ge x_i\ge -mu$ for any $i$) is also an upper bound, so $b\le c\wedge mu\le c$; hence $b=\sup_G x_i$.

Next, we verify the Archimedean property. Suppose $e\ge 0$ and $ne\le d$ for all $n\ge 1$ and some $d\in G$. Choose $m$ with $d\le mu$ and set $b=\sup_n ne\in I_m$. Since left translation preserves suprema, $e+b=\sup_n(n+1)e=b$, forcing $e=0$.

Thus $G$ is an Archimedean $\ell$-group, and hence abelian by \cite[Theorem~4.2]{Dvurecenskij2002} or \cite{Darnel1995}.
\end{proof}

\section*{Declaration of generative AI and AI-assisted technologies in the manuscript preparation process}
During the preparation of this work the author used Kimi K3.1 Pro (Moonshot AI) in order to assist with exploring proof ideas, verifying arguments, and improving the readability and language of the manuscript. After using this tool/service, the author reviewed and edited the content as needed and takes full responsibility for the content of this manuscript.

\bigskip
\noindent
Jiangsu Second Normal University \\
Email: \href{mailto:gzhang1993@outlook.com}{gzhang1993@outlook.com}

\end{document}